\documentclass[12pt,a4paper]{amsart}

\usepackage[top=2cm,bottom=2cm,left=2cm,right=2cm]{geometry}
\usepackage{amsmath,amssymb,amsthm,mathtools}
\usepackage{enumitem}
\usepackage{tikz}
\usepackage{pgfplots}
\usepackage{booktabs}
\usepackage{array}
\usepackage{multirow}
\usepackage{fancyhdr}
\usepackage{xcolor}
\usepackage{colortbl}
\usepackage{empheq}
\usepackage{hyperref}
\usepackage{shuffle}
\pgfplotsset{compat=1.18}

\theoremstyle{plain}
\newtheorem{theorem}{Theorem}[section]

\newtheorem{lemma}[theorem]{Lemma}

\newtheorem{corollary}{Corollary}[section]

\theoremstyle{definition}

\theoremstyle{remark}
\newtheorem{remark}{Remark}[section]

\numberwithin{equation}{section}

\title{\textbf{Recovering the turning number of a planar closed curve via hyperbolic development}}

\author{Wentao Dou}

\date{\today}

\address{Institute of Mathematical Sciences, ShanghaiTech University, Pudong, Shanghai, China}

\email{douwt2025@shanghaitech.edu.cn}

\begin{document}
\maketitle

\begin{abstract}
We study the recovery of the turning number of a regular planar closed curve from its signature. Using Cartan development in $\mathrm{SO}(2,1)$ and its action on the hyperbolic boundary, we obtain an explicit recovery formula in terms of the signature coefficients. The construction requires only $C^1$ regularity. For $C^{1,\alpha}$ curves, where $0<\alpha\leq1$, we establish a direction approximation error of order $O(\lambda^{-\alpha})$ and give a sufficient scale bound for recovering the turning number by nearest-integer rounding.
\end{abstract}


\section{Introduction}

The path signature describes a curve through its iterated integrals of all orders. It encodes the curve as a formal series in the completed tensor algebra, preserving the order in which the path is traversed and providing an algebraic structure compatible with concatenation. The first level records the total increment, the second contains signed area information, and higher levels reflect more complex path features. Signatures thus provide an algebraic tool for studying the geometry of curves.

Path signature theory originates in Kuo-Tsai Chen's work on iterated integrals and noncommutative formal power series. In 1954, Chen studied exponential homomorphisms with iterated integrals as coefficients, laying the foundation for representing paths by noncommutative formal series \cite{Chen1954}. He subsequently investigated the algebraic structure of path integrals, geometric invariants, and faithful representations of paths \cite{Chen1957,Chen1958}. These works form the early foundations of modern signature theory. Chen later systematically surveyed iterated path integrals and their topological applications \cite{Chen1977}.

In modern analysis, Lyons's rough path theory further revealed the role of iterated integrals in controlled differential equations: suitable higher iterated integrals supply information not recorded by the driving path alone, providing a stable framework for equations driven by irregular signals \cite{Lyons1998}. For signatures, multiplicative functionals, and controlled differential equations, see \cite{LQ2002,LCL2007}. For rough path theory and stochastic applications, see \cite{FV2010,FH2020}.

To define the signature, let $\gamma:[0,T]\to\mathbb R^d$ be a continuous path of bounded variation. Write
\[
T((\mathbb R^d))
:=
\prod_{m=0}^{\infty}(\mathbb R^d)^{\otimes m},
\qquad
(\mathbb R^d)^{\otimes0}:=\mathbb R,
\]
for the completed tensor algebra. The signature of $\gamma$ is defined by
\[
S(\gamma)
:=
1+\sum_{m=1}^{\infty}
\int_{0<t_1<\cdots<t_m<T}
d\gamma(t_1)\otimes\cdots\otimes d\gamma(t_m)
\in T((\mathbb R^d)).
\]
The map $\gamma\mapsto S(\gamma)$ is called the signature map.

\begin{remark}
Since $\gamma$ is continuous and of bounded variation, all these iterated integrals are defined in the Riemann--Stieltjes sense.
\end{remark}

Let $e_1,\ldots,e_d$ be the standard basis of $\mathbb R^d$. For a word $w=(i_1,\ldots,i_m)$, define the signature coefficient
\[
S_w(\gamma)
:=
\int_{0<t_1<\cdots<t_m<T}
d\gamma_{i_1}(t_1)\cdots d\gamma_{i_m}(t_m),
\]
and adopt the convention $S_{\varnothing}(\gamma)=1$ for the empty word. Then
\[
S(\gamma)
=
1+\sum_{m=1}^{\infty}
\sum_{i_1,\ldots,i_m=1}^{d}
S_{i_1,\ldots,i_m}(\gamma)\,
e_{i_1}\otimes\cdots\otimes e_{i_m}.
\]

Signature coefficients satisfy the shuffle identity. Write $u\shuffle v$ for the shuffle product of $u$ and $v$, namely the sum of all interleavings preserving the internal order of each word, with multiplicities. Extending signature coefficients linearly in the word gives
\[
S_u(\gamma)S_v(\gamma)
=
S_{u\shuffle v}(\gamma).
\]

Algebraically, the shuffle identity is equivalent to the signature being group-like for the standard Hopf algebra structure on the completed tensor algebra with primitive generators. Chen's work also shows that the formal logarithm of the signature is a Lie series generated by $e_1,\ldots,e_d$:
\[
\log S(\gamma)
=
\sum_{k=1}^{\infty}
\frac{(-1)^{k+1}}{k}\bigl(S(\gamma)-1\bigr)^k
\in \widehat{\mathcal L}(\mathbb R^d).
\]
Here $\widehat{\mathcal L}(\mathbb R^d)$ denotes the completion of the free Lie algebra with respect to tensor degree, with the Lie bracket given by the commutator in the tensor algebra. Each homogeneous component of $\log S(\gamma)$ is thus a linear combination of iterated Lie brackets of standard basis vectors, and
\[
S(\gamma)=\exp\bigl(\log S(\gamma)\bigr).
\]
The exponential and logarithm are formal series. These results connect signatures with free Lie algebras. Ree further characterized the relationship between shuffle identities and Lie elements \cite{Chen1957,Ree1958}. For a systematic treatment, see \cite{Reutenauer1993}.

Paths admit two natural operations: concatenation and reversal. For continuous bounded variation paths
\[
\gamma_1:[0,T_1]\to\mathbb R^d,
\qquad
\gamma_2:[0,T_2]\to\mathbb R^d,
\]
translate the second path so that its initial point coincides with the endpoint of the first path, and then traverse the two paths successively to obtain $\gamma_1*\gamma_2$. Explicitly,
\[
(\gamma_1*\gamma_2)(u)
=
\begin{cases}
\gamma_1(u),&0\leq u\leq T_1,\\[2mm]
\gamma_2(u-T_1)+\gamma_1(T_1)-\gamma_2(0),
&T_1\leq u\leq T_1+T_2.
\end{cases}
\]
The reversal of $\gamma:[0,T]\to\mathbb R^d$ is
\[
\gamma^{-1}(u)=\gamma(T-u),
\qquad u\in[0,T].
\]
The signature satisfies
\[
S(\gamma_1*\gamma_2)=S(\gamma_1)\otimes S(\gamma_2),
\qquad
S(\gamma^{-1})=S(\gamma)^{-1}.
\]
Here $\otimes$ between formal series denotes multiplication in the completed tensor algebra, induced by tensor products with degrees added. These identities relate path operations to tensor algebra operations. Chen established the corresponding algebraic theory and faithful representation results for piecewise regular paths \cite{Chen1957,Chen1958}.

Hambly--Lyons extended uniqueness to continuous bounded variation paths, proving that two paths have the same signature exactly when they are tree-like equivalent \cite{HamblyLyons2010}. This equivalence describes redundancies invisible to the signature, including cancellation by retracing a path. After identifying initial-point translations and quotienting by tree-like equivalence, the signature induces an injective homomorphism on the reduced path group with values in the invertible elements $T((\mathbb R^d))^\times$ of the completed tensor algebra. It therefore gives a faithful representation of the reduced path group.

Boedihardjo, Geng, Lyons, and Yang extended uniqueness to weakly geometric rough paths \cite{BGLY2016}. Le Jan--Qian proved that Brownian Stratonovich signatures almost surely determine the sample paths \cite{LJQ2013}. Boedihardjo--Geng developed related methods for a class of non-Markovian processes \cite{BG2015}. These results demonstrate the identifying power of signatures in different regularity and probabilistic settings.

These properties also motivate applications to sequential data analysis. For signatures as path features, see \cite{Lyons2014,CK2026}. Chevyrev--Oberhauser characterized stochastic process distributions by normalized signature moments \cite{CO2022}. Kir\'aly--Oberhauser developed kernel methods for sequential data \cite{KO2019}. Salvi et al. formulated signature kernel computation as a Goursat-type partial differential equation \cite{SCFLY2021}. Extracting interpretable information from signatures thus has both theoretical and practical significance.

Uniqueness provides a theoretical basis for reconstruction but does not directly supply a procedure. Constructively recovering paths and extracting geometry from signature coefficients are central to signature inversion. Lyons--Xu used hyperbolic development and asymptotics of rescaled development endpoints to recover terminal directions of smooth curves and explicitly reconstruct piecewise linear paths \cite{LX17}. Their symmetrization method combines higher iterated integrals to recover local increments and naturally parametrized $C^1$ curves, with estimates depending on the signature level and the continuity of the derivative \cite{LX18}. For monotone paths, Chang, Duffield, Ni, and Xu constructed random lattice paths from a probabilistic interpretation of coefficients and controlled deviations through large deviations \cite{CDNX17}. Geng combined extended signatures, geometric partitions, and polygonal approximation to reconstruct tree-reduced rough paths \cite{Geng2017}. Fermanian, Chang, Lyons, and Biau studied the insertion method, including convergence rates for piecewise linear paths and the numerical implementation of the method \cite{FCLB2024}.

Recovering local differential information is another important direction. Lyons--Xu related higher-order asymptotics of development directions to endpoint derivatives \cite{LX17}. 

Length recovery is closely related to development. Hambly--Lyons studied the length of smooth paths through the asymptotics of higher signature levels \cite{HamblyLyons2010}. Chang, Lyons, and Ni studied supermultiplicativity and asymptotics of normalized signature norms \cite{CLN2018}, and Boedihardjo--Geng's nonvanishing results advanced this direction \cite{BG2019}. Boedihardjo--Geng also developed planar paths into $\mathrm{SL}_2(\mathbb R)$ and analyzed angle equations to recover length under specific local directional conditions \cite{BG2023}. Development and directional dynamics thus convert signature algebra into path geometry.

Signature inversion extends to geometric invariants and underlying spaces. Diehl, Prei\ss, Ruddy, and Tapia combined moving frames and log signatures to construct integral invariants associated with orthogonal group actions \cite{DPRT2023}. Liu--Wang averaged signatures of shortest geodesics on compact connected Lie groups and used trace operations induced by a given bi-invariant Riemannian metric to recover diameter, dimension, volume, and scalar curvature \cite{LW2026Lie}. These average signatures demonstrate the recovery of global geometry of an underlying space.

For planar closed curves, Boedihardjo, Ni, and Qian related certain signature and log-signature coefficients to moments of the winding number function and studied signature uniqueness for simple curves \cite{BNQ2014}. The winding number measures how many times a closed curve
winds around a point not on the curve, whereas the turning
number records the total rotation of its unit tangent.
The turning number is invariant under regular homotopy.
Our work provides an explicit recovery of this topological
invariant from the full signature.

We study the turning number of a planar closed curve, the signed number of rotations of its unit tangent during one traversal. This integer records accumulated directional change and cannot be determined from endpoint tangent directions alone. The Whitney--Graustein theorem classifies regular homotopy classes by turning number \cite{Whitney1937}. Under stronger regularity assumptions, it can also be expressed by integrating the signed curvature. See \cite{doCarmo1976}. Recovery therefore requires approximating tangent directions while preserving full rotations along their continuous evolution.

Using hyperbolic development, we construct an auxiliary unit-circle curve using the boundary action. For a regular $C^1$ curve, this auxiliary curve converges uniformly to the unit tangent curve as the scale increases. When chosen with the same initial angle, the continuous lifts also converge uniformly. We then consider the curve traced by the development endpoint as the scale varies and use its continuous angle lift to record the accumulated rotation. From this angle increment and the signature expansion, we recover the turning number. No second derivatives are required. Stronger H\"older regularity yields quantitative estimates.

For a regular $C^1$ curve of length $L>0$, we use the interval $[0,1]$ and choose a parametrization such that $|\dot\gamma(t)|\equiv L$. Our main result is as follows.

\begin{theorem}\label{thm:main}
Let $\gamma:[0,1]\to\mathbb R^2$ be a naturally parametrized regular $C^1$ closed curve with length $L>0$ such that $\dot\gamma(0)=\dot\gamma(1)$. Its turning number $\operatorname{turn}(\gamma)$ can be explicitly recovered from its full signature $S(\gamma)$.
\end{theorem}

From Theorems~\ref{thm:turning-recovery} and~\ref{thm:explicit-turning-number}, we obtain the main theorem. Section~2 introduces Cartan development and its signature expansion. Section~3 studies asymptotics and tangent approximation. Section~4 proves turning number recovery via continuous angle lifts and gives explicit expressions.

\section*{Acknowledgement}
This work is partially supported by the National Key R\&D Program of China (No. 2023YFA1010900)

\section*{AI use disclosure}
We used ChatGPT during the development and drafting of this paper to explore questions, possible formulations, and proof strategies. We also used it to assist with computations and literature searches, review arguments, and improve the exposition. This assistance included suggestions for intermediate claims, proof steps, and corrections. All mathematical statements, proofs, computational results, and references were independently checked by the authors, who take sole responsibility for the contents of the paper.

\section{Path development in \texorpdfstring{$\mathrm{SO}(d,1)$}{SO(d,1)}}

Let $\gamma:[0,1]\to\mathbb R^d$ be a naturally parametrized regular $C^{1}$ curve of length $L>0$. Then
\[
\dot\gamma(t)=L\theta(t),\qquad |\theta(t)|=1.
\]
Thus $\theta\in C^{0}([0,1],S^{d-1})$.

Consider the Lorentzian inner product on $\mathbb R^{d+1}$,
\[
I(x,y) := \sum_{j=1}^{d}x_jy_j-x_{d+1}y_{d+1}.
\]
The hyperboloid model of hyperbolic space is
\[
\mathbb H^d = \{x\in\mathbb R^{d+1}:I(x,x)=-1,\ x_{d+1}>0\}.
\]
At each $x\in\mathbb H^d$, the tangent space is
\[
T_x\mathbb H^d = \{v\in\mathbb R^{d+1}:I(x,v)=0\}.
\]
The restriction of $I$ to this tangent space is positive
definite and defines the Riemannian metric on $\mathbb H^d$.

We write $\mathrm{SO}(d,1)$ for the group of linear
transformations preserving $I$, having determinant $1$,
and mapping $\mathbb H^d$ onto itself.
These transformations preserve the induced metric and
orientation, and their restrictions to $\mathbb H^d$
constitute its orientation-preserving isometry group.
Thus, our notation $\mathrm{SO}(d,1)$ refers to the identity
component of the special Lorentz group.

Using right-invariant vector fields, we identify its
Lie algebra with
\[
\mathfrak{so}(d,1)
=
\left\{
\begin{pmatrix}
A&\beta\\
\beta^{\mathsf T}&0
\end{pmatrix}
:
A^{\mathsf T}=-A,\quad
A\in\mathbb R^{d\times d},\quad
\beta\in\mathbb R^d
\right\},
\]
with bracket $[U,V]=VU-UV$.
Define the linear map
\[
F:\mathbb R^d\longrightarrow\mathfrak{so}(d,1),
\qquad
F(x)
=
\begin{pmatrix}
0&x\\
x^{\mathsf T}&0
\end{pmatrix}.
\]
For $\lambda\geq0$, put $\gamma_\lambda=\lambda\gamma$. Its Cartan development $\Gamma_\lambda:[0,1]\to\mathrm{SO}(d,1)$ solves
\[
\dot\Gamma_\lambda(t)
=\lambda F(\dot\gamma(t))\Gamma_\lambda(t),
\qquad
\Gamma_\lambda(0)=\mathrm{id}.
\tag{1}\label{eq:cartan-development}
\]
Using the action of $\mathrm{SO}(d,1)$ on $S^{d-1}$, choose $\xi_0\in S^{d-1}$ and write
\[
\Gamma_\lambda(t)
\begin{pmatrix}\xi_0\\1\end{pmatrix}
=
\begin{pmatrix}x_\lambda(t)\\r_\lambda(t)\end{pmatrix},
\qquad x_\lambda(t)\in\mathbb R^d.
\]
Since $\Gamma_\lambda(t)$ preserves the Lorentzian inner product and $|\xi_0|=1$, we have $|x_\lambda(t)|^2=r_\lambda(t)^2$. The vector is nonzero, so $r_\lambda(t)\neq0$. Since $r_\lambda$ is continuous and $r_\lambda(0)=1$, we have $r_\lambda(t)>0$. Define
\[
\xi_\lambda(t)=\frac{x_\lambda(t)}{r_\lambda(t)}\in S^{d-1},
\]
that is,
\begin{equation}
\Gamma_\lambda(t)
\begin{pmatrix}\xi_0\\1\end{pmatrix}
=
r_\lambda(t)
\begin{pmatrix}\xi_\lambda(t)\\1\end{pmatrix}.
\tag{2}\label{eq:cone-development}
\end{equation}
This normalization describes the action of $\Gamma_\lambda(t)$ on $\xi_0$. Initially,
\[
r_\lambda(0)=1,\qquad \xi_\lambda(0)=\xi_0.
\]

We derive the equation for \(\xi_\lambda\). Differentiating \eqref{eq:cone-development} gives
\[
\dot\Gamma_\lambda(t)
\begin{pmatrix}\xi_0\\1\end{pmatrix}
=
\dot r_\lambda(t)
\begin{pmatrix}\xi_\lambda(t)\\1\end{pmatrix}
+
r_\lambda(t)
\begin{pmatrix}\dot\xi_\lambda(t)\\0\end{pmatrix}.
\tag{3}\label{eq:cone-product-rule}
\]
Since \(\dot\gamma(t)=L\theta(t)\) and \(\Gamma_\lambda\) satisfies \eqref{eq:cartan-development}, we have
\[
\dot\Gamma_\lambda(t)
=\lambda L \cdot F(\theta(t)) \cdot \Gamma_\lambda(t).
\]
Hence
\[
\begin{aligned}
\dot\Gamma_\lambda(t)
\begin{pmatrix}\xi_0\\1\end{pmatrix}
&=\lambda L \cdot F(\theta(t))
\cdot \Gamma_\lambda(t)
\begin{pmatrix}\xi_0\\1\end{pmatrix}\\
&=\lambda L\cdot r_ \lambda(t)
\begin{pmatrix}
0&\theta(t)\\
\theta(t)^{\mathsf T}&0
\end{pmatrix}
\begin{pmatrix}\xi_\lambda(t)\\1\end{pmatrix}\\
&=\lambda L \cdot r_\lambda(t)
\begin{pmatrix}
\theta(t)\\
\langle\theta(t),\xi_\lambda(t)\rangle
\end{pmatrix}.
\end{aligned}
\tag{4}\label{eq:cone-development-derivative}
\]
From \eqref{eq:cone-product-rule} and \eqref{eq:cone-development-derivative}, we obtain
\[
\dot r_\lambda(t)\xi_\lambda(t)
+r_\lambda(t)\dot\xi_\lambda(t)
=\lambda Lr_\lambda(t)\theta(t),
\tag{5}\label{eq:cone-spatial-component}
\]
and
\[
\dot r_\lambda(t)
=\lambda L \cdot r_\lambda(t)
\langle\theta(t),\xi_\lambda(t)\rangle.
\tag{6}\label{eq:cone-radial-component}
\]
Substituting \eqref{eq:cone-radial-component} into \eqref{eq:cone-spatial-component} gives
\[
r_\lambda(t)\dot\xi_\lambda(t)
=
\lambda L\cdot r_\lambda(t)
\cdot
\Bigl(
\theta(t)-\langle\theta(t),\xi_\lambda(t)\rangle\xi_\lambda(t)
\Bigr).
\]
Since \(r_\lambda(t)>0\), we can divide by \(r_\lambda(t)\) to obtain the equation for \(\xi _ \lambda (t)\):
\[
\dot\xi_\lambda(t)
=\lambda L\Bigl(
\theta(t)-\langle\theta(t),\xi_\lambda(t)\rangle \cdot  \xi_\lambda(t)
\Bigr),
\qquad
\xi_\lambda(0)=\xi_0.
\tag{7}\label{eq:boundary-development}
\]
Henceforth, we take \(\xi_0=\theta(0)\), the initial unit tangent.

We give an explicit expression for $\xi_\lambda(1)$ in terms of $S(\gamma)$. First, $\xi_0=\theta(0)$ is recoverable from the signature using the Lyons--Xu inversion procedure for naturally parametrized $C^1$ curves \cite{LX18}.

\begin{lemma}\label{lem:initial-direction}
Let $\gamma:[0,1]\to\mathbb R^d$ be a naturally parametrized regular $C^{1}$ curve. Its initial unit tangent $\theta(0)$ can be recovered from $S(\gamma)$ by the Lyons--Xu inversion procedure.
\end{lemma}

\begin{proof}
The reversed curve $\gamma^{-1}(t)=\gamma(1-t)$ is a regular $C^1$ curve with terminal unit tangent $-\theta(0)$. The Lyons--Xu inversion procedure \cite{LX18} recovers it up to translation and orientation-preserving reparametrization and hence determines its terminal unit tangent. Since
\[
S(\gamma^{-1})=S(\gamma)^{-1},
\]
we can recover $-\theta(0)$, and hence $\theta(0)$, by applying this procedure to the coefficients of $S(\gamma)^{-1}$. This argument uses only the existing $C^1$ inversion result and does not depend on the estimates or the turning number recovery established below.
\end{proof}

The lemma provides a procedure for recovering the initial direction from $S(\gamma)$. The Picard expansion expresses $\Gamma_\lambda(1)$ as a convergent signature series. Normalizing this expression gives the following result.

\begin{lemma}\label{lem:boundary-endpoint-recovery}
For the curve $\gamma$ considered above, with length $L>0$, the endpoint $\xi_\lambda(1)$ can be explicitly recovered from the full signature $S(\gamma)$.
\end{lemma}

\begin{proof}
Since $F$ is linear, we obtain by Picard iteration
\[
\begin{aligned}
\Gamma_\lambda(t)
&=\mathrm{id}
+\sum_{m=1}^{\infty}\lambda^m
\int_{0<u_1<\cdots<u_m<t}
F(d\gamma(u_m))\cdots F(d\gamma(u_1))\\
&=\mathrm{id}
+\sum_{m=1}^{\infty}\lambda^m
\sum_{i_1,\ldots,i_m=1}^{d}
S_{i_1,\ldots,i_m}(\gamma|_{[0,t]})
F(e_{i_m})\cdots F(e_{i_1}).
\end{aligned}
\tag{8}\label{eq:development-signature-series}
\]
The term of degree $m$ has operator norm at most $(\lambda Lt)^m/m!$. Thus, for each fixed $\lambda$, the series converges uniformly in $t\in[0,1]$. The sum of the operator norms of all terms in the word expansion is bounded by
\[
\sum_{m=0}^{\infty}
\frac{(\sqrt{d}\lambda Lt)^m}{m!}<\infty,
\]
so the word expansion also converges absolutely.

Write the group action as
\[
\Gamma_\lambda(t)
\begin{pmatrix}\xi_0\\1\end{pmatrix}
=
\begin{pmatrix}x_\lambda(t)\\r_\lambda(t)\end{pmatrix}
=
r_\lambda(t)
\begin{pmatrix}\xi_\lambda(t)\\1\end{pmatrix},
\qquad x_\lambda(t)\in\mathbb R^d.
\]
Since $r_\lambda(t)>0$, the auxiliary curve on the unit sphere is
\[
\xi_\lambda(t)=\frac{x_\lambda(t)}{r_\lambda(t)}.
\]
We compute $x_\lambda(1)$ and $r_\lambda(1)$ using the Picard expansion.

Observe that
\[
F(e_i)
\begin{pmatrix}x\\r\end{pmatrix}
=
\begin{pmatrix}re_i\\x_i\end{pmatrix},
\qquad x\in\mathbb R^d,\quad r\in\mathbb R.
\]
Repeated application of this identity gives, for products with an odd number of factors,
\[
F(e_{i_{2k+1}})\cdots F(e_{i_1})
\begin{pmatrix}\xi_0\\1\end{pmatrix}
=
\begin{pmatrix}
\displaystyle
\left(\prod_{j=1}^{k}
\delta_{i_{2j-1},i_{2j}}\right)e_{i_{2k+1}}
\\[2mm]
\displaystyle
(\xi_0)_{i_1}
\prod_{j=1}^{k}\delta_{i_{2j},i_{2j+1}}
\end{pmatrix},
\qquad k\geq0,
\]
and for products with an even number of factors,
\[
F(e_{i_{2k}})\cdots F(e_{i_1})
\begin{pmatrix}\xi_0\\1\end{pmatrix}
=
\begin{pmatrix}
\displaystyle
(\xi_0)_{i_1}
\left(\prod_{j=1}^{k-1}
\delta_{i_{2j},i_{2j+1}}\right)e_{i_{2k}}
\\[2mm]
\displaystyle
\prod_{j=1}^{k}\delta_{i_{2j-1},i_{2j}}
\end{pmatrix},
\qquad k\geq1.
\]
Here $\delta_{ij}$ is the Kronecker delta, and empty products equal $1$.

Substituting these expressions into \eqref{eq:development-signature-series} at $t=1$ and summing the odd and even levels separately, we obtain the following formulas. For each $i=1,\ldots,d$,
\begin{equation}\tag{9}\label{eq:spatial-endpoint-signature}
\begin{aligned}
\bigl(x_\lambda(1)\bigr)_i
={}&(\xi_0)_i\\
&+\sum_{k=0}^{\infty}\lambda^{2k+1}
\sum_{j_1,\ldots,j_k=1}^{d}
S_{j_1,j_1,\ldots,j_k,j_k,i}(\gamma)\\
&+\sum_{k=0}^{\infty}\lambda^{2k+2}
\sum_{a,j_1,\ldots,j_k=1}^{d}
(\xi_0)_a
S_{a,j_1,j_1,\ldots,j_k,j_k,i}(\gamma).
\end{aligned}
\end{equation}
The last coordinate is
\[
\begin{aligned}
r_\lambda(1)
={}&1\\
&+\sum_{k=1}^{\infty}\lambda^{2k}
\sum_{j_1,\ldots,j_k=1}^{d}
S_{j_1,j_1,\ldots,j_k,j_k}(\gamma)\\
&+\sum_{k=0}^{\infty}\lambda^{2k+1}
\sum_{a,j_1,\ldots,j_k=1}^{d}
(\xi_0)_a
S_{a,j_1,j_1,\ldots,j_k,j_k}(\gamma).
\end{aligned}
\]
When $k=0$, the indices $j_1,\ldots,j_k$ and their sums are omitted. These series converge uniformly and absolutely on bounded scale intervals. The factorial bounds imply the same convergence for derivatives of every order with respect to the scale parameter.

The endpoint coordinates are therefore
\[
\bigl(\xi_\lambda(1)\bigr)_i
=
\frac{\bigl(x_\lambda(1)\bigr)_i}{r_\lambda(1)},
\qquad i=1,\ldots,d.
\tag{10}\label{eq:boundary-endpoint-signature}
\]

Equation~\eqref{eq:boundary-endpoint-signature} explicitly expresses $\xi_\lambda(1)$ through signature coefficients. Lemma~\ref{lem:initial-direction} determines $\xi_0=\theta(0)$ as well. For every $\lambda\geq0$, these expressions therefore explicitly recover $\xi_\lambda(1)$ from $S(\gamma)$.

\end{proof}

\section{Asymptotic properties of the developed curve}

We study the relation between $\xi_\lambda$ and the unit tangent curve $\theta$ as $\lambda\to\infty$.

\begin{lemma}\label{lem:direction-estimate}
Let $\gamma:[0,1]\to\mathbb R^d$ be a naturally parametrized regular $C^1$ curve with length $L>0$, and let $\xi_\lambda$ solve \eqref{eq:boundary-development} with $\xi_\lambda(0)=\theta(0)$. As $\lambda\to+\infty$, $\xi_\lambda$ converges uniformly to $\theta$ on $[0,1]$:
\[
\lim_{\lambda\to+\infty}
\sup\limits_{t\in[0,1]}
|\xi_\lambda(t)-\theta(t)|=0.
\]
\end{lemma}

\begin{proof}
Set
\[
e_\lambda(t)=\theta(t)-\xi_\lambda(t).
\]
Since $|\theta|=|\xi_\lambda|=1$,
\[
1-\langle\theta,\xi_\lambda\rangle
=\frac12|e_\lambda|^2.
\]
Equation~\eqref{eq:boundary-development} becomes
\[
\dot\xi_\lambda+\lambda L\xi_\lambda
=\lambda L\theta
+\frac{\lambda L}{2}|e_\lambda|^2\xi_\lambda.
\]
Multiplying by the integrating factor $e^{\lambda Lt}$ and integrating, we obtain the following identity using $\xi_\lambda(0)=\theta(0)$:
\[
\begin{aligned}
\xi_\lambda(t)
={}&e^{-\lambda Lt}\theta(0)
+\lambda L\int_0^t e^{-\lambda L(t-s)}\theta(s)\,ds\\
&+\frac{\lambda L}{2}
\int_0^t e^{-\lambda L(t-s)}
|e_\lambda(s)|^2\xi_\lambda(s)\,ds.
\end{aligned}
\]
Using
\[
e^{-\lambda Lt}
+\lambda L\int_0^t e^{-\lambda L(t-s)}\,ds=1,
\]
we obtain
\[
\begin{aligned}
e_\lambda(t)
={}&e^{-\lambda Lt}\bigl(\theta(t)-\theta(0)\bigr)+\lambda L\int_0^t e^{-\lambda L(t-s)}
\bigl(\theta(t)-\theta(s)\bigr)\,ds\\
&-\frac{\lambda L}{2}
\int_0^t e^{-\lambda L(t-s)}
|e_\lambda(s)|^2\xi_\lambda(s)\,ds\\
&:=h_\lambda(t)-\frac{\lambda L}{2}
\int_0^t e^{-\lambda L(t-s)}
|e_\lambda(s)|^2\xi_\lambda(s)\,ds.
\end{aligned}
\tag{11}\label{eq:error-integral-identity}
\]

We first estimate $|h_\lambda(t)|$. Since $\theta$ is continuous on $[0,1]$, it is uniformly continuous: for every $\varepsilon>0$ there exists $\delta\in(0,1)$ such that $|t-s|<\delta$ implies \(|\theta(t)-\theta(s)|<\varepsilon.\)

For $t\in[\delta,1]$,
\[
\begin{aligned}
|h_\lambda(t)|
&\leq
e^{-\lambda Lt}|\theta(t)-\theta(0)|
+\lambda L\int_0^t e^{-\lambda L(t-s)}
|\theta(t)-\theta(s)|\,ds\\
&\leq
2e^{-\lambda Lt}
+2\lambda L\int_0^{t-\delta}
e^{-\lambda L(t-s)}\,ds\\
&\quad+
\varepsilon\lambda L\int_{t-\delta}^t
e^{-\lambda L(t-s)}\,ds\\
&=
2e^{-\lambda Lt}
+2\bigl(e^{-\lambda L\delta}-e^{-\lambda Lt}\bigr)
+\varepsilon\bigl(1-e^{-\lambda L\delta}\bigr)\\
&\leq
2e^{-\lambda L\delta}+\varepsilon.
\end{aligned}
\]

For $0\leq t<\delta$, uniform continuity gives
\(
|h_\lambda(t)|
\leq
\varepsilon e^{-\lambda Lt}
+\varepsilon\lambda L
\int_0^t e^{-\lambda L(t-s)}\,ds=\varepsilon.
\)

Consequently,
\[
\sup\limits_{t\in[0,1]}|h_\lambda(t)|
\leq\varepsilon+2e^{-\lambda L\delta}.
\]
Fix $\varepsilon$ and its corresponding $\delta$ and let $\lambda\to\infty$. Then
\[
\limsup_{\lambda\to\infty}
\sup\limits_{t\in[0,1]}|h_\lambda(t)|\leq\varepsilon.
\]
Since $\varepsilon>0$ is arbitrary,
\[
\lim_{\lambda\to\infty}
\sup\limits_{t\in[0,1]}|h_\lambda(t)|=0.
\]

For sufficiently large $\lambda$, we have
$\sup\limits_{s\in[0,1]}|h_\lambda(s)|<1/2$.
Since $|\xi_\lambda|=1$, taking norms in
\eqref{eq:error-integral-identity} gives
\[
|e_\lambda(t)|
\leq
\sup\limits_{s\in[0,1]}|h_\lambda(s)|
+\frac{\lambda L}{2}
\int_0^t e^{-\lambda L(t-s)}|e_\lambda(s)|^2\,ds.
\tag{12}\label{eq:error-integral-inequality}
\]
Define the constant function
\[
v(t)\equiv
2\sup\limits_{s\in[0,1]}|h_\lambda(s)|.
\]
Then $0\leq v(t)<1$.

A direct computation yields
\[
v(t)\geq
\sup\limits_{s\in[0,1]}|h_\lambda(s)|
+\frac{\lambda L}{2}
\int_0^t e^{-\lambda L(t-s)}v(s)^2\,ds.
\]

We apply the integral comparison principle with
$u(t)=|e_\lambda(t)|$ and the constant function $v$ defined above.
The preceding inequality shows that $v$ satisfies
the reverse inequality to
\eqref{eq:error-integral-inequality}.
Moreover, the kernel
$\frac{\lambda L}{2}e^{-\lambda L(t-s)}$ is nonnegative
for $0\leq s\leq t\leq1$, and the function $r\mapsto r^2$
is nondecreasing and locally Lipschitz on $[0,\infty)$.
Since $u$ and $v$ are continuous and nonnegative,
the integral comparison principle \cite{Walter1970} yields
\[
|e_\lambda(t)|\leq v(t),
\qquad t\in[0,1].
\]
Taking the supremum over $t\in[0,1]$ gives
\[
\sup\limits_{t\in[0,1]}|\xi_\lambda(t)-\theta(t)|
\leq 2\sup\limits_{s\in[0,1]}|h_\lambda(s)|\longrightarrow0.
\]
This proves the claim.

\end{proof}

To obtain a quantitative convergence rate, we further assume that \(\gamma\) has \(C^{1,\alpha}\) regularity, where \(0<\alpha\leq1\).

\begin{corollary}\label{rem:holder-direction-estimate}
Under the assumptions of Lemma~\ref{lem:direction-estimate}, suppose $\gamma$ is a $C^{1,\alpha}$ curve with length $L>0$, where $0<\alpha\leq1$, and write
\[
[\theta]_\alpha
:=
\sup\limits_{0\leq s<t\leq1}
\frac{|\theta(t)-\theta(s)|}{|t-s|^\alpha}.
\]
If $\lambda> \frac{(2[\theta]_\alpha)^{1/\alpha} }{L}$, then for every $t\in[0,1]$,
\[
|\xi_\lambda(t)-\theta(t)|
\leq
\frac{2[\theta]_\alpha}{(\lambda L)^\alpha}
\bigl(1-e^{-\lambda Lt}\bigr)^\alpha.
\]
In particular,
\[
\sup\limits_{t\in[0,1]}|\xi_\lambda(t)-\theta(t)|
=O(\lambda^{-\alpha}),
\qquad \lambda\to\infty.
\]
\end{corollary}

\begin{proof}
We use the notation introduced in Lemma~\ref{lem:direction-estimate}. By the definition of the H\"older seminorm, we have
\[
|h_\lambda(t)|
\leq[\theta]_\alpha
\left(
e^{-\lambda Lt}t^\alpha
+\lambda L\int_0^t
e^{-\lambda L(t-s)}(t-s)^\alpha\,ds
\right).
\]
The weights have total mass $1$, and integration by parts gives
\[
e^{-\lambda Lt}t
+\lambda L\int_0^t e^{-\lambda L(t-s)}(t-s)\,ds
=
\frac{1-e^{-\lambda Lt}}{\lambda L}.
\]
Jensen's inequality for the concave function $v\mapsto v^\alpha$ gives
\[
\begin{aligned}
&e^{-\lambda Lt}t^\alpha
+\lambda L\int_0^t
e^{-\lambda L(t-s)}(t-s)^\alpha\,ds\\
&\qquad\leq
\left(
e^{-\lambda Lt}t
+\lambda L\int_0^t
e^{-\lambda L(t-s)}(t-s)\,ds
\right)^\alpha\\
&\qquad=
\frac{(1-e^{-\lambda Lt})^\alpha}{(\lambda L)^\alpha}.
\end{aligned}
\]
Hence
\[
|h_\lambda(t)|
\leq
\frac{[\theta]_\alpha}{(\lambda L)^\alpha}
(1-e^{-\lambda Lt})^\alpha.
\]

Since $e_\lambda$ satisfies \eqref{eq:error-integral-identity} and $|\xi_\lambda|=1$, we have
\[
\begin{aligned}
|e_\lambda(t)|
\leq{}&
\frac{[\theta]_\alpha}{(\lambda L)^\alpha}
(1-e^{-\lambda Lt})^\alpha\\
&+\frac{\lambda L}{2}
\int_0^t e^{-\lambda L(t-s)}
|e_\lambda(s)|^2\,ds.
\end{aligned}
\tag{13}\label{eq:holder-error-integral-inequality}
\]
Set
\[
v_\lambda(t)
:=
\frac{2[\theta]_\alpha}{(\lambda L)^\alpha}
(1-e^{-\lambda Lt})^\alpha.
\]
Since $(\lambda L)^\alpha>2[\theta]_\alpha$, we have $0\leq v_\lambda(t)<1$. Moreover, $v_\lambda$ is nondecreasing in $t$. Using these two properties, we obtain
\[
\begin{aligned}
&\frac{[\theta]_\alpha}{(\lambda L)^\alpha}
(1-e^{-\lambda Lt})^\alpha
+\frac{\lambda L}{2}
\int_0^t e^{-\lambda L(t-s)}v_\lambda(s)^2\,ds\\
&\qquad\leq
\frac12v_\lambda(t)
+\frac12v_\lambda(t)^2(1-e^{-\lambda Lt})\\
&\qquad\leq
\frac12v_\lambda(t)+\frac12v_\lambda(t)^2\\
&\qquad\leq v_\lambda(t).
\end{aligned}
\tag{14}\label{eq:holder-comparison-integral-inequality}
\]
We compare the two integral inequalities using the positive part
\[
\bigl(|e_\lambda(t)|-v_\lambda(t)\bigr)_+
:=
\max\bigl\{|e_\lambda(t)|-v_\lambda(t),0\bigr\}.
\]
Subtracting \eqref{eq:holder-comparison-integral-inequality} from
\eqref{eq:holder-error-integral-inequality} and using
$|e_\lambda|\leq2$ and $0\leq v_\lambda<1$, we obtain
\[
\begin{aligned}
\bigl(|e_\lambda(t)|-v_\lambda(t)\bigr)_+
&\leq
\frac{\lambda L}{2}
\int_0^t e^{-\lambda L(t-s)}
\bigl(|e_\lambda(s)|+v_\lambda(s)\bigr)\\
&\qquad\qquad\cdot
\bigl(|e_\lambda(s)|-v_\lambda(s)\bigr)_+\,ds\\
&\leq
\frac{3\lambda L}{2}
\int_0^t
\bigl(|e_\lambda(s)|-v_\lambda(s)\bigr)_+\,ds.
\end{aligned}
\]
By Gronwall's inequality, we have $\bigl(|e_\lambda(t)|-v_\lambda(t)\bigr)_+\leq0$, and hence
\[
|\xi_\lambda(t)-\theta(t)|
=|e_\lambda(t)|
\leq v_\lambda(t).
\]
Taking the supremum over $t\in[0,1]$ yields
\[
\sup\limits_{t\in[0,1]}|\xi_\lambda(t)-\theta(t)|
\leq
\frac{2[\theta]_\alpha}{(\lambda L)^\alpha},
\]
which establishes the claimed convergence rate.
\end{proof}

\section{Recovering the turning number of a planar closed curve}

We study planar turning numbers and therefore take $d=2$.

Using the natural parametrization above, let $\gamma:[0,1]\to\mathbb R^2$ be a regular $C^1$ curve satisfying
\(
\gamma(0)=\gamma(1),
\qquad
\theta(0)=\theta(1).
\)

\medskip
\noindent\textbf{Use of the Lyons--Xu reconstruction theorem.}
Our recovery procedure uses the reconstruction theorem of
Lyons--Xu for naturally parametrized $C^1$ curves \cite{LX18}.
Specifically, we first recover the initial unit tangent
$\theta(0)$ from the full signature $S(\gamma)$,
as explained in Lemma~\ref{lem:initial-direction}.
This information determines the initial vector for the development
and ensures that the development direction and the unit tangent
agree at the initial point. We can therefore apply the approximation
estimates in Section~3 and the comparison of angle lifts below.
Thus, the initial tangent is not assumed to be known in advance:
we recover it using the Lyons--Xu result before explicitly recovering
the turning number through hyperbolic boundary development.
\medskip

Choose a continuous angle lift $\vartheta:[0,1]\to\mathbb R$ of $\theta$ such that
\[
\theta(t)
=\bigl(\cos\vartheta(t),\sin\vartheta(t)\bigr).
\]
The turning number of $\gamma$ is
\[
\operatorname{turn}(\gamma)
=\frac{\vartheta(1)-\vartheta(0)}{2\pi}\in\mathbb Z.
\]
Two lifts differ by a constant integer multiple of $2\pi$, so the definition is independent of the lift.

Section~3 proves uniform convergence of $\xi_\lambda$ to $\theta$ as $\lambda\to\infty$. Choosing the same initial angle, we now prove convergence of their continuous lifts in $\mathbb R$ and hence convergence of their accumulated angles.

For each $\lambda\geq0$, choose a continuous lift $\varphi_\lambda:[0,1]\to\mathbb R$ of $\xi_\lambda$ satisfying
\[
\xi_\lambda(t)
=\bigl(\cos\varphi_\lambda(t),\sin\varphi_\lambda(t)\bigr),
\qquad
\varphi_\lambda(0)=\vartheta(0).
\tag{15}\label{eq:development-angle-lift}
\]

\begin{lemma}\label{lem:angle-lift-convergence}
Let $\gamma$ satisfy the above assumptions, with length $L>0$. As $\lambda\to\infty$,
\[
\sup\limits_{t\in[0,1]}
|\varphi_\lambda(t)-\vartheta(t)|
\longrightarrow0.
\]
More precisely, for sufficiently large $\lambda$,
\[
\sup\limits_{t\in[0,1]}
|\varphi_\lambda(t)-\vartheta(t)|
\leq
2\arcsin\left(
\sup\limits_{u\in[0,1]}|h_\lambda(u)|
\right).
\]
In particular,
\[
\lim_{\lambda\to\infty}
\bigl(\varphi_\lambda(1)-\varphi_\lambda(0)\bigr)
=
\vartheta(1)-\vartheta(0)
=
2\pi\operatorname{turn}(\gamma).
\]
\end{lemma}

\begin{proof}

From Lemma~\ref{lem:direction-estimate} and its proof, we obtain
\(
\sup\limits_{u\in[0,1]}|h_\lambda(u)|\rightarrow0,
\)
and for sufficiently large $\lambda$,
\(
\sup\limits_{t\in[0,1]}|\xi_\lambda(t)-\theta(t)|
\leq
2\sup\limits_{u\in[0,1]}|h_\lambda(u)|.
\)

Choose $\lambda$ sufficiently large that
\(
\sup\limits_{u\in[0,1]}|h_\lambda(u)|<\frac12.
\)
Then
\(
\sup\limits_{t\in[0,1]}|\xi_\lambda(t)-\theta(t)|<1.
\)

We first show that, for every \(t\in [0,1]\),
\(
|\varphi_\lambda(t)-\vartheta(t)|<\pi.
\)

Indeed, $\varphi_\lambda-\vartheta$ is continuous and initially
\(
\varphi_\lambda(0)-\vartheta(0)=0.
\)
If its absolute value reached $\pi$, the intermediate value theorem would give $t^*\in[0,1]$ with
\(
|\varphi_\lambda(t^*)-\vartheta(t^*)|=\pi.
\)
At that time,
\(
|\xi_\lambda(t^*)-\theta(t^*)|=2,
\)
a contradiction.

Since
\(
|\xi_\lambda(t)-\theta(t)|^2
=
4\sin^2\left(
\frac{\varphi_\lambda(t)-\vartheta(t)}{2}
\right)
\)
and $|\varphi_\lambda(t)-\vartheta(t)|<\pi$, it follows that
\[
\begin{aligned}
|\varphi_\lambda(t)-\vartheta(t)|
&=
2\arcsin\left(
\frac{|\xi_\lambda(t)-\theta(t)|}{2}
\right)\\
&\leq
2\arcsin\left(
\sup\limits_{u\in[0,1]}|h_\lambda(u)|
\right).
\end{aligned}
\]
Take the supremum over $t\in[0,1]$ and let $\lambda\to\infty$ to obtain uniform convergence.

Finally, $\varphi_\lambda(0)=\vartheta(0)$ gives
\[
\bigl|
\varphi_\lambda(1)-\varphi_\lambda(0)
-\bigl(\vartheta(1)-\vartheta(0)\bigr)
\bigr|
=
|\varphi_\lambda(1)-\vartheta(1)|
\longrightarrow0.
\]
The final assertion follows from the definition of the turning number.
\end{proof}

The lemma shows that the angle accumulated along the developed curve approximates the total change in the tangent angle. The continuous lifts take values in $\mathbb R$ and retain full rotations. For finite $\lambda$, $\xi_\lambda$ need not be closed, so its accumulated angle need not be a multiple of $2\pi$.

We explain how to recover this accumulated angle from $S(\gamma)$. For a fixed $t\in[0,1]$, regard $\varphi_\lambda(t)$ as a function of $\lambda\geq 0$ and write
\(
\psi_t(\lambda):=\varphi_\lambda(t).
\)

The initial condition $\varphi_\lambda(0)=\vartheta(0)$ gives \(
\psi_0(\lambda)=\vartheta(0)
\). For $\lambda=0$, the curve is identically equal to $\theta(0)$, so its lift with the prescribed initial value is constant. For every \(t\in[0,1]\),
\(
\psi_t(0)=\varphi_0(t)=\vartheta(0).
\)

In particular, write
\(
\psi(\lambda):=\psi_1(\lambda)=\varphi_\lambda(1).
\)

We show that $\psi$ is the continuous lift of $\lambda\mapsto\xi_\lambda(1)$ and obtain a recovery formula.

\begin{theorem}\label{thm:turning-recovery}
Let $\gamma$ satisfy the above assumptions, with length $L>0$. Its turning number can be explicitly recovered from $S(\gamma)$. For all sufficiently large $\lambda$,
\[
\operatorname{turn}(\gamma)
=
\left\lfloor
\frac{\psi(\lambda)-\psi(0)}{2\pi}
+\frac12
\right\rfloor,
\]
where $\lfloor\cdot\rfloor$ is the floor function.
\end{theorem}

\begin{proof}
We first prove that $\psi_t$ is continuous in $\lambda$ for each fixed $t\in[0,1]$.

By continuous dependence on parameters for \eqref{eq:boundary-development}, $\xi_\lambda$ depends continuously on $\lambda$ in the uniform norm on $[0,1]$. Since the lifts $\varphi_\lambda$ have the same initial value, we can apply the comparison argument used in the proof of Lemma~\ref{lem:angle-lift-convergence} to two nearby parameter values. We therefore obtain continuity of $\psi_t(\lambda)=\varphi_\lambda(t)$ in $\lambda$ for every fixed $t\in[0,1]$.

By definition,
\[
\xi_\lambda(t)
=
\bigl(\cos\psi_t(\lambda),\sin\psi_t(\lambda)\bigr),
\qquad
\psi_t(0)=\vartheta(0).
\]
Since $\psi_t$ is continuous and satisfies these identities, it is the continuous angle lift of the curve $\lambda\mapsto\xi_\lambda(t)$ with initial value $\vartheta(0)$.

In particular, $\psi=\psi_1$ is the continuous angle lift of the curve $\lambda\mapsto\xi_\lambda(1)$.

By the signature expansion in Lemma~\ref{lem:boundary-endpoint-recovery}, we can explicitly recover $\xi_\lambda(1)$ for every $\lambda\geq0$ from $S(\gamma)$, and hence the entire curve $\lambda\mapsto\xi_\lambda(1)$. Taking its continuous angle lift then recovers the increment $\psi(\lambda)-\psi(0)$. Uniqueness of lifts ensures that this increment is independent of the choice of initial angle.

Changing the initial angle adds a constant integer multiple of $2\pi$ and leaves this increment unchanged.

Since $\psi_1(0)=\psi_0(\lambda)=\vartheta(0)$, we have \(
\psi(\lambda)-\psi(0)
=\psi_1(\lambda)-\psi_1(0)=\psi_1(\lambda)-\psi_0(\lambda)
=\varphi_\lambda(1)-\varphi_\lambda(0).
\)
Using this identity, the definition of $\operatorname{turn}(\gamma)$, and Lemma~\ref{lem:angle-lift-convergence}, we obtain
\[
\left|
\frac{\psi(\lambda)-\psi(0)}{2\pi}
-\operatorname{turn}(\gamma)
\right|=
\frac{1}{2\pi}
|\varphi_\lambda(1)-\vartheta(1)|
\rightarrow0.
\]
For sufficiently large $\lambda$, the error is below $1/2$. Since $\operatorname{turn}(\gamma)\in\mathbb Z$, nearest-integer rounding gives
\[
\operatorname{turn}(\gamma)
=
\left\lfloor
\frac{\psi(\lambda)-\psi(0)}{2\pi}
+\frac12
\right\rfloor.
\]
\end{proof}

\begin{theorem}\label{thm:explicit-turning-number}
Let $\gamma$ satisfy the above assumptions, with length $L>0$. Its turning number is given by
\[
\operatorname{turn}(\gamma)
=
\frac{1}{2\pi}
\lim_{\lambda\to\infty}
\int_0^\lambda
\frac{
\bigl(x_\mu(1)\bigr)_1
\partial_\mu\bigl(x_\mu(1)\bigr)_2
-
\bigl(x_\mu(1)\bigr)_2
\partial_\mu\bigl(x_\mu(1)\bigr)_1
}{
r_\mu(1)^2
}\,d\mu.
\]
Here $x_\mu(1)$ is explicitly given by \eqref{eq:spatial-endpoint-signature}, and $\partial_\mu$ denotes differentiation with respect to $\mu$. This explicitly recovers the turning number from $S(\gamma)$.
\end{theorem}

\begin{proof}
The expansion~\eqref{eq:spatial-endpoint-signature} in Lemma~\ref{lem:boundary-endpoint-recovery} explicitly expresses $x_\mu(1)$ in terms of $S(\gamma)$. The factorial bounds in \eqref{eq:development-signature-series} imply uniform absolute convergence of the expansion and its termwise derivative with respect to $\mu$ on bounded scale intervals, allowing termwise differentiation.

In particular, $\mu\mapsto x_\mu(1)$ is smooth.

Since \(\Gamma_\mu(1)\) preserves the future light cone, we obtain from \eqref{eq:cone-development}
\[
\xi_\mu(1)=\frac{x_\mu(1)}{r_\mu(1)},
\qquad
|x_\mu(1)|=r_\mu(1)>0.
\]
Thus $\mu\mapsto\xi_\mu(1)$ and its lift $\psi$ are smooth. Differentiating
\[
\xi_\mu(1)
=
\bigl(\cos\psi(\mu),\sin\psi(\mu)\bigr)
\]
with respect to $\mu$ gives
\[
\partial_\mu\xi_\mu(1)
=
\psi'(\mu)
\bigl(-\sin\psi(\mu),\cos\psi(\mu)\bigr).
\]
Hence
\[
\psi'(\mu)
=
\det\bigl(\xi_\mu(1),\partial_\mu\xi_\mu(1)\bigr).
\]

Differentiating the normalization identity, we obtain
\[
\partial_\mu\xi_\mu(1)
=
\frac{\partial_\mu x_\mu(1)}{r_\mu(1)}
-
\frac{\partial_\mu r_\mu(1)}{r_\mu(1)^2}
x_\mu(1).
\]
By the bilinearity of the determinant, we have
\[
\begin{aligned}
\psi'(\mu)
&=
\frac{
\det\bigl(x_\mu(1),\partial_\mu x_\mu(1)\bigr)
}{
r_\mu(1)^2
}\\
&\quad-
\frac{\partial_\mu r_\mu(1)}{r_\mu(1)^3}
\det\bigl(x_\mu(1),x_\mu(1)\bigr)\\
&=
\frac{
\det\bigl(x_\mu(1),\partial_\mu x_\mu(1)\bigr)
}{
r_\mu(1)^2
}.
\end{aligned}
\]
Using $r_\mu(1)^2=|x_\mu(1)|^2$ yields
\[
\psi'(\mu)
=
\frac{
\bigl(x_\mu(1)\bigr)_1
\partial_\mu\bigl(x_\mu(1)\bigr)_2
-
\bigl(x_\mu(1)\bigr)_2
\partial_\mu\bigl(x_\mu(1)\bigr)_1
}{
r_\mu(1)^2
}.
\]
The denominator equals $r_\mu(1)^2>0$, so the integrand is continuous on finite scale intervals. Integrating from $0$ to $\lambda$ gives
\[
\psi(\lambda)-\psi(0)
=
\int_0^\lambda
\frac{
\bigl(x_\mu(1)\bigr)_1
\partial_\mu\bigl(x_\mu(1)\bigr)_2
-
\bigl(x_\mu(1)\bigr)_2
\partial_\mu\bigl(x_\mu(1)\bigr)_1
}{
r_\mu(1)^2
}\,d\mu.
\]

The proof of Theorem~\ref{thm:turning-recovery} gives
\[
\psi(\lambda)-\psi(0)
=
\varphi_\lambda(1)-\varphi_\lambda(0).
\]
Since $\varphi_\lambda(0)=\vartheta(0)$, we obtain from Lemma~\ref{lem:angle-lift-convergence} and the preceding identity
\[
\begin{aligned}
\lim_{\lambda\to\infty}
\bigl(\psi(\lambda)-\psi(0)\bigr)
&=\vartheta(1)-\vartheta(0)\\
&=2\pi\operatorname{turn}(\gamma).
\end{aligned}
\]
The integral therefore has a finite limit as $\lambda\to\infty$. Dividing by $2\pi$, we obtain the formula.

Finally, Lemma~\ref{lem:initial-direction} recovers $\xi_0=\theta(0)$ from $S(\gamma)$, so the formula gives an explicit recovery procedure using only the full signature.
\end{proof}

If $\gamma$ is $C^{1,\alpha}$, quantitative estimates give an explicit lower bound on $\lambda$, allowing finite-scale recovery by rounding.

\begin{corollary}\label{cor:quantitative-turning-recovery}
Under the assumptions of Theorem~\ref{thm:explicit-turning-number}, suppose $\gamma$ is a $C^{1,\alpha}$ curve with length $L>0$, where $0<\alpha\leq1$, and write
\[
[\theta]_\alpha
=
\sup\limits_{0\leq s<t\leq1}
\frac{|\theta(t)-\theta(s)|}{|t-s|^\alpha}.
\]
For every
\[
\lambda>\frac{(2[\theta]_\alpha)^{1/\alpha}}{L},
\]
the turning number of $\gamma$ is recovered by
\[
\operatorname{turn}(\gamma)
=
\left\lfloor
\frac{1}{2\pi}
\int_0^\lambda
\frac{
\bigl(x_\mu(1)\bigr)_1
\partial_\mu\bigl(x_\mu(1)\bigr)_2
-
\bigl(x_\mu(1)\bigr)_2
\partial_\mu\bigl(x_\mu(1)\bigr)_1
}{
r_\mu(1)^2
}\,d\mu
+\frac12
\right\rfloor,
\]
where $\lfloor\cdot\rfloor$ is the floor function.
\end{corollary}

\begin{proof}
Since $(\lambda L)^\alpha>2[\theta]_\alpha$, we obtain from Corollary~\ref{rem:holder-direction-estimate}
\[
\sup\limits_{t\in[0,1]}|\xi_\lambda(t)-\theta(t)|
\leq
\frac{2[\theta]_\alpha}{(\lambda L)^\alpha}
(1-e^{-\lambda L})^\alpha
<1.
\]
Since $\varphi_\lambda(0)=\vartheta(0)$ and the preceding direction error is less than $1$, the comparison argument in the proof of Lemma~\ref{lem:angle-lift-convergence} gives $|\varphi_\lambda(t)-\vartheta(t)|<\pi$. It follows that
\[
\begin{aligned}
\sup\limits_{t\in[0,1]}
|\varphi_\lambda(t)-\vartheta(t)|
&\leq
2\arcsin\left(
\frac12
\sup\limits_{t\in[0,1]}|\xi_\lambda(t)-\theta(t)|
\right)\\
&\leq
2\arcsin\left(
\frac{[\theta]_\alpha}{(\lambda L)^\alpha}
(1-e^{-\lambda L})^\alpha
\right).
\end{aligned}
\]

The proof of Theorem~\ref{thm:turning-recovery} gives $\psi(\lambda)=\varphi_\lambda(1)$ and $\psi(0)=\vartheta(0)$. Thus
\[
\begin{aligned}
\left|
\frac{\psi(\lambda)-\psi(0)}{2\pi}
-\operatorname{turn}(\gamma)
\right|
&=
\frac{|\varphi_\lambda(1)-\vartheta(1)|}{2\pi}\\
&\leq
\frac1\pi\arcsin\left(
\frac{[\theta]_\alpha}{(\lambda L)^\alpha}
(1-e^{-\lambda L})^\alpha
\right)\\
&<
\frac1\pi\arcsin\frac12
=\frac16<\frac12.
\end{aligned}
\]
Since $\operatorname{turn}(\gamma)\in\mathbb Z$, rounding gives
\[
\operatorname{turn}(\gamma)
=
\left\lfloor
\frac{\psi(\lambda)-\psi(0)}{2\pi}
+\frac12
\right\rfloor.
\]
Substitute the integral expression for $\psi(\lambda)-\psi(0)$ from Theorem~\ref{thm:explicit-turning-number} to conclude.
\end{proof}

For a nonnegative integer $N$, define $x_\mu^{[N]}$ to be the
truncation of the series for $x_\mu(1)$ in
\eqref{eq:spatial-endpoint-signature} obtained by retaining only
powers of $\mu$ of degree at most $N$.
Explicitly, for $i=1,2$, set
\[
\begin{aligned}
(x_\mu^{[N]})_i
={}&(\xi_0)_i\\
&+\sum_{\substack{k\geq0\\2k+1\leq N}}\mu^{2k+1}
\sum_{j_1,\ldots,j_k=1}^{2}
S_{j_1,j_1,\ldots,j_k,j_k,i}(\gamma)\\
&+\sum_{\substack{k\geq0\\2k+2\leq N}}\mu^{2k+2}
\sum_{a,j_1,\ldots,j_k=1}^{2}
(\xi_0)_a
S_{a,j_1,j_1,\ldots,j_k,j_k,i}(\gamma).
\end{aligned}
\]
An empty sum is understood to be zero, and when $k=0$, the indices
$j_1,\ldots,j_k$ are omitted as before.
Thus $x_\mu^{[N]}$ is a vector-valued polynomial in $\mu$ of degree
at most $N$, with $x_0^{[N]}=\xi_0$.
Since a term of degree $m$ involves signature coefficients indexed
by words of length $m$, this truncation uses only signature levels
$0,1,\ldots,N$, together with the initial direction $\xi_0=\theta(0)$.

\begin{corollary}\label{cor:holder-truncated-recovery}
Let $\gamma:[0,1]\to\mathbb R^2$ be a naturally parametrized regular $C^{1,\alpha}$ closed curve with length $L>0$, where $0<\alpha\leq1$. Suppose that $\theta(0)=\theta(1)$ and that $\theta(0)$ is known.

If
\(
\lambda>
\frac{(2[\theta]_\alpha)^{1/\alpha}}{L},
N\geq5\lambda L,
\)
then $x_\mu^{[N]}\neq0$ for all $\mu\in[0,\lambda]$, and
\[
\operatorname{turn}(\gamma)
=
\left\lfloor
\frac1{2\pi}
\int_0^\lambda
\frac{
(x_\mu^{[N]})_1\partial_\mu(x_\mu^{[N]})_2
-
(x_\mu^{[N]})_2\partial_\mu(x_\mu^{[N]})_1
}{
|x_\mu^{[N]}|^2
}\,d\mu
+\frac12
\right\rfloor.
\]
Here $x_\mu^{[N]}$ is the polynomial defined above.
\end{corollary}

\begin{proof}
We estimate the truncation error.

For every $\mu\in[0,\lambda]$, the Picard estimates give
\[
|x_\mu^{[N]}-x_\mu(1)|
\leq
\sqrt2\sum_{m=N+1}^{\infty}
\frac{(\lambda L)^m}{m!}.
\]
Equation~\eqref{eq:cone-radial-component} gives
\[
|x_\mu(1)|=r_\mu(1)
=
\exp\left(
\mu L\int_0^1
\langle\theta(t),\xi_\mu(t)\rangle\,dt
\right)
\geq e^{-\mu L}
\geq e^{-\lambda L}.
\]
Hence
\[
\frac{|x_\mu^{[N]}-x_\mu(1)|}{|x_\mu(1)|}
\leq
\sqrt2\,e^{\lambda L}
\sum_{m=N+1}^{\infty}
\frac{(\lambda L)^m}{m!}.
\]

The factorial inequality $(N+1+j)!\geq(N+1)!\,j!$ gives
\[
\sum_{m=N+1}^{\infty}\frac{(\lambda L)^m}{m!}
=
\frac{(\lambda L)^{N+1}}{(N+1)!}
\sum_{j=0}^{\infty}
\frac{(N+1)!}{(N+1+j)!}(\lambda L)^j
\leq
e^{\lambda L}
\frac{(\lambda L)^{N+1}}{(N+1)!}.
\]
Using $(N+1)!\geq\bigl((N+1)/e\bigr)^{N+1}$ and the condition
$N\geq5\lambda L$, we obtain
\[
\begin{aligned}
\sqrt2\,e^{\lambda L}
\sum_{m=N+1}^{\infty}\frac{(\lambda L)^m}{m!}
&\leq
\sqrt2\,e^{2\lambda L}
\left(\frac{e\lambda L}{N+1}\right)^{N+1}\\
&\leq
\sqrt2\,e^{2\lambda L}
\left(\frac e5\right)^{N+1}\\
&\leq
\frac{\sqrt2\,e}{5}<1.
\end{aligned}
\]
For every $\mu\in[0,\lambda]$, we therefore have
\[
|x_\mu^{[N]}-x_\mu(1)|<|x_\mu(1)|.
\]
Consequently, we have
\[
|x_\mu^{[N]}|
\geq
|x_\mu(1)|-|x_\mu^{[N]}-x_\mu(1)|>0,
\]
and
\[
\begin{aligned}
\langle x_\mu^{[N]},x_\mu(1)\rangle
&=
|x_\mu(1)|^2
+
\langle x_\mu^{[N]}-x_\mu(1),x_\mu(1)\rangle\\
&\geq
|x_\mu(1)|^2
-
|x_\mu^{[N]}-x_\mu(1)|\,|x_\mu(1)|\\
&>0.
\end{aligned}
\]

Choose a continuous angle lift $\psi_N$ of the curve $\mu\mapsto x_\mu^{[N]}/|x_\mu^{[N]}|$ such that
\[
\frac{x_\mu^{[N]}}{|x_\mu^{[N]}|}
=
\bigl(\cos\psi_N(\mu),\sin\psi_N(\mu)\bigr),
\qquad
\psi_N(0)=\psi(0).
\]
From
\(
\langle x_\mu^{[N]},x_\mu(1)\rangle>0,
\)
we obtain

\[
\begin{aligned}
\frac{\langle x_\mu^{[N]},x_\mu(1)\rangle}
{|x_\mu^{[N]}|\,|x_\mu(1)|}
&=
\cos\psi_N(\mu)\cos\psi(\mu)
+\sin\psi_N(\mu)\sin\psi(\mu)\\
&=\cos\bigl(\psi_N(\mu)-\psi(\mu)\bigr)\\
&>0.
\end{aligned}
\]

Since $\psi_N-\psi$ is continuous, vanishes at $\mu=0$, and satisfies $\cos(\psi_N-\psi)>0$, we have
\[
|\psi_N(\mu)-\psi(\mu)|<\frac{\pi}{2},
\qquad \mu\in[0,\lambda].
\]

The proof of Corollary~\ref{cor:quantitative-turning-recovery} gives
\[
\begin{aligned}
&\left|
\frac{\psi_N(\lambda)-\psi_N(0)}{2\pi}
-\operatorname{turn}(\gamma)
\right|\\
&\quad\leq
\frac{|\psi_N(\lambda)-\psi(\lambda)|}{2\pi}
+
\left|
\frac{\psi(\lambda)-\psi(0)}{2\pi}
-\operatorname{turn}(\gamma)
\right|\\
&\quad<
\frac14+\frac16
=\frac5{12}<\frac12.
\end{aligned}
\]
Thus, nearest-integer rounding recovers the turning number.

Since $x_\mu^{[N]}$ is a nonvanishing polynomial curve, its normalization and lift are smooth and satisfy
\[
\psi_N'(\mu)
=
\frac{
(x_\mu^{[N]})_1\partial_\mu(x_\mu^{[N]})_2
-
(x_\mu^{[N]})_2\partial_\mu(x_\mu^{[N]})_1
}{
|x_\mu^{[N]}|^2
}.
\]
Integrating from $0$ to $\lambda$ proves the formula.
\end{proof}

\begin{remark}
Lyons--Xu established an $O(\lambda^{-1})$ terminal-direction approximation for hyperbolic developments of regular $C^2$ curves \cite[Theorem~3.4]{LX17}. Applying this result to the reversed curve yields an approximation to $\theta(0)$.
\end{remark}

\end{document}